\documentclass[3p,times]{elsarticle}

\usepackage{amsmath,amssymb,amsthm}
\usepackage{mathtools}
\usepackage{placeins}
\usepackage[colorlinks=true,linkcolor=blue,citecolor=blue,urlcolor=blue]{hyperref}
\biboptions{sort&compress}

\newtheorem{theorem}{Theorem}[section]

\newtheorem{definition}{Definition}[section]
\newtheorem{lemma}[theorem]{Lemma}

\newtheorem{assumption}{Assumption}[section]
\newtheorem*{remark}{Remark}

\numberwithin{equation}{section}
\allowdisplaybreaks[2]

\journal{}
\begin{document}
\begin{frontmatter}
\title{Error Analysis of the Neural Network Basis Method for Elliptic Problems on Hypersurfaces\tnoteref{funding}}
\cortext[mycorrespondingauthor]{Corresponding author}
\author[sjtu]{Xing Guo}
\ead{gx1610018@sjtu.edu.cn}
\author[sjtu]{Jianguo Huang\corref{mycorrespondingauthor}}
\ead{jghuang@sjtu.edu.cn}
\author[sjtu]{Jiongduo Xie}
\ead{sjtu6931165@sjtu.edu.cn}
\tnotetext[funding]{The work was partially supported by NSFC (Grant no. 12571390).}
\address[sjtu]{School of Mathematical Sciences, and MOE-LSC, Shanghai Jiao Tong University, Shanghai 200240, China}

\begin{abstract}
We propose and analyze a neural network basis method for linear elliptic problems on compact, connected hypersurfaces without boundary. The method uses fixed \(\operatorname{ReLU}^k\) basis functions restricted from the ambient Euclidean space to the hypersurface. We evaluate surface differential operators using extrinsic formulas and determine the output coefficients by least-squares collocation. With a bound on the output coefficients, we derive Sobolev approximation error estimates on the hypersurface in terms of the covering radius of the basis parameters. For sufficiently smooth functions and well-distributed basis parameters, the approximation exponent is asymptotically optimal as the dimension of the hypersurface tends to infinity. We further establish an expected error estimate for random collocation by exploiting PDE stability and Rademacher complexity, with explicit dependence on the numbers of basis functions and collocation points. A numerical experiment on a torus illustrates the accuracy of the proposed method.
\end{abstract}

\end{frontmatter}

\section{Introduction}\label{section-introduction}

Linear elliptic partial differential equations (PDEs) on hypersurfaces arise in a wide range of applications. They describe steady diffusion along interfaces~\cite[Section~3.1]{Dziuk-2013-FiniteElementMethods} and the equilibrium deformation of thin elastic shells~\cite{Ciarlet-1998-IntroductionLinearShell}. In geometry processing, the surface biharmonic operator is used to define distances for shape analysis~\cite{Lipman-2010-BiharmonicDistance}. We consider a compact, connected, orientable \(C^r\) hypersurface \(\Gamma\subset\mathbb{R}^{d+1}\) without boundary, with \(r\geq 2\). Let \(\mathcal{L}_\Gamma\) be a linear elliptic differential operator on \(\Gamma\) whose kernel consists of the constant functions. For a compatible source \(f\), we seek \(u\) with
\begin{equation}
    \label{pde: manifold pde}
    \mathcal{L}_\Gamma u = f \quad \text{on } \Gamma,
    \qquad \int_\Gamma u\,\operatorname{d}A = 0,
\end{equation}
where \(\operatorname{d}A\) denotes surface measure. The zero-mean condition fixes the additive constant in the solution. An important example of \(\mathcal{L}_\Gamma\) is the Laplace--Beltrami operator \(\Delta_\Gamma\).

Surface PDE solvers use several representations of the geometry. Surface finite element methods~\cite{Dziuk-2013-FiniteElementMethods,Xiao-2019-GradientRecoveryAdaptive,Wu-2025-StabilizedNonconformingFinite} use surface triangulations, and mixed finite volume methods~\cite{Du-2009-AnalysisMixedFinite} also use the associated dual meshes. Parallel domain decomposition methods~\cite{Qin-2025-ParallelDomainDecomposition} use local coordinate grids on overlapping patches, whereas the closest point method~\cite{Macdonald-2009-ImplicitClosestPoint} uses a Cartesian background grid. Meshless alternatives include kernel methods based on narrow-band embedding~\cite{Cheung-2018-KernelEmbeddingMethod} and extrinsic collocation~\cite{Chen-2020-ExtrinsicMeshlessCollocation}. Our method uses a single set of fixed ambient basis functions. We assemble the collocation matrix from ambient derivatives and geometric data at surface points, without a mesh or local coordinates.

Neural PDE solvers include the Deep Ritz method~\cite{E-2018-DeepRitzMethod}, physics-informed neural networks (PINNs)~\cite{Raissi-2019-PhysicsInformedNeural}, and weak adversarial networks~\cite{Zang-2020-WeakAdversarialNetworks}. Several methods fix the hidden-layer parameters and solve only for the output coefficients. Examples include local extreme learning machines~\cite{Dong-2021-LocalExtremeLearning}, the random feature method~\cite{Chen-2022-BridgingTraditionalMachine}, transferable neural networks~\cite{Zhang-2024-TransferableNeuralNetworks}, and the neural network basis method~\cite{Huang-2025-NeuralNetworkBasis}. For surface PDEs, researchers have developed PINNs based on extrinsic formulas~\cite{Tang-2022-ExtrinsicApproachPhysics}, shallow PINNs for stationary and evolving surfaces~\cite{Hu-2024-ShallowPhysicsInformed}, and geometry-aware transferable neural networks~\cite{Cheng-2026-GeometryAwareTransferable}. Existing analyses give energy norm estimates for the finite neuron method~\cite{Xu-2020-FiniteNeuronMethod} and quantify approximation and sampling errors in the Deep Ritz method~\cite{Lu-2021-PrioriGeneralizationAnalysis}. For fixed hidden-layer parameters, X.~Liu et~al.~\cite[Theorems~2.2 and~7.1]{Liu-2025-IntegralRepresentationsSobolev} derived Sobolev approximation bounds on Euclidean domains and used Rademacher complexity to bound the expected squared \(H^1\) error of an empirical energy minimizer. Analyses of PINNs relate the expected loss to a regularized empirical loss~\cite{Shin-2020-ConvergencePhysicsInformed} and the solution error to training and quadrature errors through PDE stability~\cite{Mishra-2023-EstimatesGeneralizationError}. For elliptic PDEs on manifolds represented by point clouds, Liang et~al.~\cite{Liang-2024-SolvingPDEsUnknown} derived a discrete \(L^2\) error estimate that accounts for both network approximation and operator discretization by diffusion maps.

For fixed \(\operatorname{ReLU}^k\) basis functions in \(\mathbb{R}^{d+1}\), the first question is how to evaluate \(\mathcal{L}_\Gamma\) on their restrictions to \(\Gamma\) without introducing local coordinates. Once the basis is fixed, only the output coefficients can vary. Under a bound on these coefficients, we need to determine how the distribution of the basis parameters and the regularity of the target function affect the Sobolev approximation error on \(\Gamma\). A further difficulty arises when both the basis parameters and the collocation points are random. The basis parameters determine the approximation space, while the collocation points determine how accurately the empirical loss approximates the surface integral of the squared residual. A solution error estimate must account for both sources of randomness.

The contributions of this work are threefold. First, we propose a neural network basis method for~\eqref{pde: manifold pde}. We restrict \(n\) fixed \(\operatorname{ReLU}^k\) basis functions \(\phi_j\) to \(\Gamma\), evaluate \(\mathcal{L}_\Gamma\) through extrinsic formulas, and determine the output coefficients by least-squares collocation. Subtracting the surface mean enforces the normalization in~\eqref{pde: manifold pde}. Second, we derive Sobolev approximation error estimates for the restricted neural network basis. For \(0<s\leq r-\tfrac12\), we use local graph coordinates to extend data in \(H^s(\Gamma)\) to \(H^{s+\frac12}(U)\) on a neighborhood \(U\) of \(\Gamma\). Since the unit normal to a \(C^r\) hypersurface is generally only \(C^{r-1}\), extending a function constantly along normals can cost a derivative. The local graph construction avoids this loss and supplies the extra half derivative required by the trace estimate. Theorem~\ref{thm: Approximation Theorem} bounds the approximation error on \(\Gamma\) in terms of the covering radius of the basis parameters on \(\mathbb{S}^{d+1}\). Under its regularity assumptions, the estimate for well-distributed parameters and \(m=k+\tfrac{d+1}{2}\) reads
\begin{equation}\label{eq: approximation error}
    \inf_{\|\boldsymbol{a}\|_2\leq M/\sqrt{n}}
    \left\|u-\sum_{j=1}^n a_j\phi_j\right\|_{H^s(\Gamma)}
    \lesssim n^{-\frac{m-s}{d+1}}\|u\|_{H^m(\Gamma)},
    \qquad M\simeq\|u\|_{H^m(\Gamma)}.
\end{equation}
The exponent in~\eqref{eq: approximation error} is \(d/(d+1)\) times the optimal exponent for fixed \(n\)-dimensional spaces and is thus asymptotically optimal as \(d\to\infty\). Third, we combine PDE stability with a Rademacher complexity bound for the class of squared residuals to estimate the error of the centered collocation solution \(\hat u_{n,N}\). We sample \(n\) basis parameters and \(N\) collocation points independently and uniformly on \(\mathbb{S}^{d+1}\) and \(\Gamma\), respectively. Under the hypotheses of Theorem~\ref{thm: biharmonic problem error estimate}, we can choose the coefficient bound \(M\) before sampling so that
\begin{equation}\label{eq: collocation error}
    \mathbb{E}\bigl[\|u-\hat u_{n,N}\|_{H^m(\Gamma)}\bigr]
    \lesssim
    \left[N^{-\frac14}+\left(\frac{\log n}{n}\right)^{\frac12+\frac{k-s}{d+1}}\right]
    \bigl(\|u\|_{H^{k+\frac{d+1}{2}}(\Gamma)}+\|f\|_{L^\infty(\Gamma)}\bigr).
\end{equation}
In~\eqref{eq: collocation error}, \(m\) and \(s\) denote the Sobolev orders in the stability and continuity estimates of Assumption~\ref{asm:operatorL}, respectively. The expectation is over both samples. The first term accounts for sampling the collocation points, and the second reflects the covering radius of the random basis parameters~\cite[Theorem~2.1]{Reznikov-2016-CoveringRadiusRandomly}.

The remainder of this paper is organized as follows. Sections~\ref{sec: Preliminaries} and~\ref{Mathematical theory} introduce the surface operators and the method, respectively. Section~\ref{sec: Theoretical analysis} establishes our two main results, the hypersurface approximation and random collocation error estimates. Section~\ref{sec: numerical experiment} tests the method on a torus without the coefficient constraint. The final section summarizes the results and outlines future work. The appendix collects the supporting proofs.

\section{Geometric setting and surface operators}
\label{sec: Preliminaries}

\subsection{Notation and intrinsic operators}

For nonnegative functions, \(f\lesssim g\) means \(f\leq Cg\) for a positive constant \(C\) independent of the variable. We write \(f\gtrsim g\) if \(g\lesssim f\), and \(f\simeq g\) if both bounds hold.

\begin{definition}
\label{def: hypersurface}
A \(d\)-dimensional \(C^r\) \textbf{hypersurface} is a \(d\)-dimensional \(C^r\) manifold \(\Gamma\subset\mathbb{R}^{d+1}\) whose inclusion \(i:\Gamma\to\mathbb{R}^{d+1}\) is an embedding.
\end{definition}

Throughout this paper, we assume that \(\Gamma\) is a compact, connected, orientable \(C^r\) hypersurface without boundary in \(\mathbb{R}^{d+1}\), with \(r\geq 2\). We denote its \(C^{r-1}\) outward unit normal field by \(\boldsymbol{\nu}=(\nu_1,\ldots,\nu_{d+1})^\intercal\).

We write \(\operatorname{d}A\) for the \(d\)-dimensional Hausdorff measure on \(\Gamma\) and \(|\Gamma|=\int_\Gamma\operatorname{d}A\) for its surface area. The spaces \(L^p(\Gamma)\) are taken with respect to \(\operatorname{d}A\), with norms
\begin{equation*}
    \|f\|_{L^p(\Gamma)} =
    \begin{cases}
        \big( \int_\Gamma |f|^p \operatorname{d}A  \big)^{\frac{1}{p}}, & 1\leq p < \infty, \\
        \operatorname{ess\,sup}_{\boldsymbol{x} \in \Gamma} |f(\boldsymbol{x})| , & p = \infty,
    \end{cases}
\end{equation*}
We denote by \(C^k(\Gamma)\), \(0\leq k\leq r\), the space of \(k\)-times continuously differentiable functions on \(\Gamma\).

Let \(g\) be the induced Riemannian metric and \(\mathrm{D}\) its Levi-Civita connection \cite{Aubin-1998-SomeNonlinearProblems}.

\begin{definition}
\label{def: differential operators on Riemannian geometry}
For \(f\in C^1(\Gamma)\), the \textbf{surface gradient} \(\nabla_\Gamma f\) is the tangential vector field satisfying
\[
g(\nabla_\Gamma f, \boldsymbol{X}) = \boldsymbol{X}(f)
\]
for all differentiable tangential vector fields \(\boldsymbol{X}\).

For a \(C^1\) tangential field \(\boldsymbol{X}\), its \textbf{surface divergence} is
\[
\operatorname{div}_\Gamma \boldsymbol{X}=C_1^1(\mathrm{D}\boldsymbol{X}),
\]
where \(C_1^1\) is the trace on the tangent space.

For \(f\in C^2(\Gamma)\), the \textbf{Laplace--Beltrami operator} is
\[
\Delta_\Gamma f=\operatorname{div}_\Gamma(\nabla_\Gamma f).
\]
\end{definition}

\subsection{Extrinsic formulations of differential operators}
\label{subsec: extrinsic formulation of differential operators}

A local-coordinate implementation of the intrinsic operators in Definition~\ref{def: differential operators on Riemannian geometry} involves evaluating the metric coefficients and their derivatives in each chart. Since the neural network basis method uses basis functions defined in the ambient space, we use extrinsic formulas to evaluate the surface operators from ambient derivatives and geometric data on \(\Gamma\) \cite{Duduchava-2006-DifferentialOperatorsBoundary}.

\begin{lemma}
\label{thm: Extrinsic gradient operator and divergence operator}
Let \(f\in C^1(\Gamma)\), let \(U\) be an open neighborhood of \(\Gamma\), and let \(\overline{f}\in C^1(U)\) be an extension of \(f\). Then
\begin{equation}
    \label{eq: Extrinsic Gradient Operator}
        \nabla_\Gamma f = \nabla \overline{f} - (\nabla \overline{f}\cdot\boldsymbol{\nu}) \boldsymbol{\nu}.
\end{equation}

For a \(C^1\) tangential vector field \(\boldsymbol{X}:\Gamma \to \mathbb{R}^{d+1}\) with extension \(\overline{\boldsymbol{X}} \in C^1(U; \mathbb{R}^{d+1})\), the surface divergence is given by
\begin{equation}
    \label{eq: Extrinsic Divergence Operator}
    \operatorname{div}_\Gamma \boldsymbol{X} = \operatorname{div} \overline{\boldsymbol{X}} - \boldsymbol{\nu}^\intercal \big(\nabla \overline{\boldsymbol{X}} \big) \boldsymbol{\nu}.
\end{equation}
\end{lemma}

The gradient and divergence formulas are independent of the chosen extensions. We write the surface gradient in component form as
\[
    \nabla_\Gamma f
        =\big(\underline{D}_1 f,\ldots,\underline{D}_{d+1} f\big)^\intercal.
\]
With these derivatives, the extended Weingarten map is \(\boldsymbol{\mathcal{H}}=(\mathcal{H}_{ij})_{i,j=1}^{d+1}\), where \(\mathcal{H}_{ij}=\underline{D}_i\nu_j\). Its trace \(H=\operatorname{tr}\boldsymbol{\mathcal{H}}\) is the mean curvature that appears in the Laplace--Beltrami formula below.

\begin{lemma}
\label{thm: Extrinsic Beltrami–Laplace operator}
Let \(f\in C^2(\Gamma)\), let \(U\) be an open neighborhood of \(\Gamma\), and let \(\overline{f}\in C^2(U)\) be an extension of \(f\). Then
\begin{equation}
    \label{eq: Extrinsic Beltrami–Laplace operator}
        \Delta_\Gamma f = \Delta \overline{f} - H(\nabla \overline{f}\cdot \boldsymbol{\nu}) - \boldsymbol{\nu}^\intercal \big( \nabla^2 \overline{f} \big) \boldsymbol{\nu}.
\end{equation}
\end{lemma}

Like the gradient and divergence formulas, this expression is independent of the chosen extension \(\overline{f}\).

\section{Neural network basis method}
\label{Mathematical theory}

We approximate the solution of the scalar linear problem \eqref{pde: manifold pde} by a linear combination of neural network basis functions. We fit the coefficients by minimizing a sampled squared-residual loss subject to a norm bound.

\subsection{Finite neuron spaces}

\begin{definition}\label{def: neural network basis}
Let \(k\) be a positive integer and let \(\{\boldsymbol{\theta}_j^*\}_{j=1}^n\subset\mathbb{S}^{d+1}\) be the parameters of the \textbf{neural network basis functions}
\[
\phi_j(\boldsymbol{x}) = \operatorname{ReLU}^k(\boldsymbol{\theta}_j^* \cdot \tilde{\boldsymbol{x}}) = \operatorname{ReLU}^k(\boldsymbol{w}_j^* \cdot \boldsymbol{x} + b_j^*) = \big(\max\{0, \boldsymbol{w}_j^* \cdot \boldsymbol{x} + b_j^*\}\big)^k, \quad j = 1, \ldots, n,
\]
where $\tilde{\boldsymbol{x}} = (\boldsymbol{x}^\intercal, 1)^\intercal$, $\boldsymbol{\theta}_j^* = ({\boldsymbol{w}_j^*}^\intercal, b_j^*)^\intercal$. We use the same symbol for each basis function and its restriction to \(\Gamma\). The \textbf{finite neuron space} \(L_n^k\) is their linear span on \(\Gamma\),
\[
L_{n}^k = \operatorname{span}\big\{ \phi_1, \phi_2, \cdots, \phi_n \big\}.
\]
\end{definition}

For \(M\geq 0\) and coefficient vectors \(\boldsymbol{a}=(a_1,\ldots,a_n)^\intercal\), define the constrained finite neuron space by
\begin{equation}\label{eq: constrained finite neuron space}
    L^k_{n,M}=\Big\{u_n=\sum_{j=1}^n a_j\phi_j \;\Big|\; \|\boldsymbol{a}\|_2\leq \frac{M}{\sqrt{n}}\Big\}.
\end{equation}
In the numerical implementation, we sample the basis parameters independently and uniformly on \(\mathbb{S}^{d+1}\).

\subsection{Residual collocation}

For a network approximation \(u_n\in L^k_{n,M}\) with coefficient vector \(\boldsymbol{a}\), the PDE residual is
\begin{equation*}
    r(\boldsymbol{x}; \boldsymbol{a}) = \mathcal{L}_\Gamma u_n(\boldsymbol{x}) - f(\boldsymbol{x}).
\end{equation*}
The continuous loss measures the squared residual over the surface,
\begin{equation}
\label{eq: loss function}
    \mathcal{J}(u_n) = \int_{\Gamma} |r(\boldsymbol{x}; \boldsymbol{a})|^2 ~ \operatorname{d}A.
\end{equation}
To approximate the surface integral, draw \(S=\{\boldsymbol{x}_i\}_{i=1}^N\) as an independent sample from the uniform probability measure \(\mathcal{P}_\Gamma\) on \(\Gamma\). We draw the collocation points independently of the random basis parameters. The resulting empirical loss is
\begin{equation}
\label{eq: discretized loss function}
    \mathcal{J}_N(u_n) = \frac{|\Gamma|}{N}\sum_{i=1}^N |r(\boldsymbol{x}_i; \boldsymbol{a})|^2.
\end{equation}

Let \(u_{n,N}\) be an exact minimizer of the empirical loss over the constrained class,
\[
    u_{n,N}\in\operatorname*{arg\,min}_{u_n\in L^k_{n,M}}\mathcal{J}_N(u_n).
\]
To express this minimization in terms of the coefficients, collect the pointwise residuals in the vector
\[
    \boldsymbol{r}(\boldsymbol{a})
       =\big(r(\boldsymbol{x}_1;\boldsymbol{a}),\ldots,r(\boldsymbol{x}_N;\boldsymbol{a})\big)^\intercal.
\]
By linearity, \(\boldsymbol{r}(\boldsymbol{a})=\boldsymbol{A}\boldsymbol{a}-\boldsymbol{b}\), with \(A_{ij}=\mathcal{L}_\Gamma\phi_j(\boldsymbol{x}_i)\) and \(b_i=f(\boldsymbol{x}_i)\). The factor \(|\Gamma|/N\) in \eqref{eq: discretized loss function} is constant in \(\boldsymbol{a}\), so we obtain a coefficient vector \(\boldsymbol{a}^*\) for \(u_{n,N}\) by solving
\begin{equation}\label{eq: least squares optimization}
    \min_{\|\boldsymbol{a}\|_2\leq M/\sqrt{n}}\|\boldsymbol{r}(\boldsymbol{a})\|_2^2
    =\min_{\|\boldsymbol{a}\|_2\leq M/\sqrt{n}}\|\boldsymbol{A}\boldsymbol{a}-\boldsymbol{b}\|_2^2.
\end{equation}
To impose the zero-mean condition in \eqref{pde: manifold pde}, subtract the surface mean of \(u_{n,N}\),
\begin{equation}\label{eq: centered collocation solution}
    \hat{u}_{n, N} =u_{n, N} - \frac{1}{|\Gamma|}\int_\Gamma u_{n, N} ~ \operatorname{d}A.
\end{equation}

\section{Error analysis}
\label{sec: Theoretical analysis}
We first relate the Sobolev norms defined by tangential derivatives on \(\Gamma\) to the corresponding norms in local coordinates. We then use these coordinates to construct an extension to the ambient space. The extension yields the neural network approximation estimates used in the collocation error analysis.

\subsection{Sobolev spaces on a hypersurface}

We first define the integer-order Sobolev spaces using weak tangential derivatives \cite[Definition 2.11]{Dziuk-2013-FiniteElementMethods}.

\begin{definition}
Let \(f \in L^1(\Gamma)\). For \(i = 1, \dots, d+1\), a function \(\underline{D}_i f \in L^1(\Gamma)\) is called the \textbf{weak derivative} of $f$ if, for all test functions \(\varphi \in C^1(\Gamma)\), the following identity holds:
\begin{equation*}
    \int_\Gamma f \underline{D}_i \varphi~\operatorname{d}A = -\int_\Gamma \varphi \underline{D}_i f ~\operatorname{d} A +  \int_\Gamma f\varphi H\nu_i~\operatorname{d} A.
\end{equation*}
The \textbf{Sobolev space} $W^{1, p}(\Gamma)$ is defined by
\begin{equation*}
    W^{1,p}(\Gamma) = \Big\{f\in L^p(\Gamma)~ \big|~ \underline{D}_i f \in L^p(\Gamma)~ \text{for}~ i=1,\cdots, d+1 \Big\}
\end{equation*}
endowed with the norm:
\begin{equation*}
    \|f\|_{W^{1, p}(\Gamma)} =
    \begin{cases}
        \big( \|f\|^p_{L^p(\Gamma)} + \sum_{i=1}^{d+1} \|\underline{D}_i f\|^p_{L^p(\Gamma)} \big)^{\frac{1}{p}}, & 1\leq p < \infty, \\
        \|f\|_{L^\infty(\Gamma)} + \sum_{i=1}^{d+1} \|\underline{D}_i f\|_{L^\infty(\Gamma)} , & p = \infty.
    \end{cases}
\end{equation*}
Set \(f^{(0)}=f\). For \(1\leq l\leq r\), let \(f^{(l)}\) collect the iterated weak derivatives \(\underline{D}_{i_1}\cdots\underline{D}_{i_l}f\) over all ordered tuples \(i_1,\ldots,i_l\in\{1,\ldots,d+1\}\). For \(p<\infty\), the \(L^p\)-norm and Gagliardo seminorm of this collection are the \(\ell^p\)-norms of the respective component norms and seminorms. For \(p=\infty\), we sum the component \(L^\infty\)-norms.

For \(k\in\mathbb{N}_+\) with \(k\leq r\), we define
\begin{equation*}
    W^{k, p}(\Gamma) = \Big\{f\in W^{k-1, p}(\Gamma)~ \big|~ \underline{D}_i f^{(k-1)} \in L^p(\Gamma)~ \text{for}~ i=1,\cdots, d+1 \Big\},
\end{equation*}
with norm
\begin{equation*}
    \|f\|_{W^{k, p}(\Gamma)} =
    \begin{cases}
        \big(\sum_{l=0}^k \| f^{(l)} \|^p_{L^p(\Gamma)} \big)^{\frac{1}{p}}, & 1\leq p < \infty, \\
        \sum_{l=0}^k \| f^{(l)} \|_{L^\infty(\Gamma)}, & p = \infty,
    \end{cases}
\end{equation*}
with the base case \(W^{0,p}(\Gamma) = L^p(\Gamma)\).
\end{definition}

We use the Gagliardo seminorm to define fractional-order Sobolev spaces on \(\Gamma\), as in the Euclidean setting \cite[Subsubsection 1.3.3]{Grisvard-2011-EllipticProblemsNonsmooth}.

\begin{definition}
For $s\in(0,1)$ and $p\in [1, \infty)$, the \textbf{fractional Sobolev space} \(W^{s,p}(\Gamma)\) is defined as:
$$
W^{s,p}(\Gamma)=\Big\{f\in L^{p}(\Gamma) \big| [f]^p_{W^{s,p}(\Gamma)} <\infty\Big\},
$$
where the Gagliardo seminorm is given by
$$
[f]^p_{W^{s,p}(\Gamma)}=\int_\Gamma\int_{\Gamma}\frac{|f(\boldsymbol{x})-f(\boldsymbol{y})|^p}{|\boldsymbol{x}-\boldsymbol{y}|^{sp+d}}~\operatorname{d}A \operatorname{d}A.
$$
The norm of \(W^{s,p}(\Gamma)\) is given by:
$$
\|f\|_{W^{s,p}(\Gamma)}=\big(\|f\|^p_{L^{p}(\Gamma)}+[f]^p_{W^{s,p}(\Gamma)}\big)^{\frac{1}{p}}.
$$
For \(s\in(1,r)\backslash\mathbb{N}\) and \(1\leq p<\infty\), we define \(W^{s,p}(\Gamma)\) by
$$
W^{s,p}(\Gamma)=\Big\{f\in W^{\lfloor s \rfloor, p}(\Gamma)~\big|~f^{(\lfloor s \rfloor)}\in W^{s-\lfloor s \rfloor, p}(\Gamma)\Big\},
$$
endowed with the norm
$$
\|f\|_{W^{s,p}(\Gamma)}=\big(\|f\|^p_{W^{\lfloor s \rfloor, p}(\Gamma)}+[f^{(\lfloor s \rfloor)}]^p_{W^{s-\lfloor s \rfloor, p}(\Gamma)}\big)^{\frac{1}{p}}.
$$
\end{definition}

Following~\cite[Definition 4.4]{Wloka-1987-PartialDifferentialEquations}, we introduce the intrinsic definition of Sobolev spaces on \(\Gamma\). First, we construct a local coordinate system and partition of unity for \(\Gamma\): there exists a set of quintuples $\big\{(U_i,O_i',\varphi_i,a_i,\xi_i)\big\}^m_{i=1}$
satisfying:

\begin{itemize}
    \item The \(U_i\) are bounded open subsets of \(\mathbb{R}^{d+1}\) that cover \(\Gamma\), and their union \(U=\bigcup_{i=1}^m U_i\) is a bounded Lipschitz domain.
    \item For any $1\leq i\leq m$: $O_i'\subset\mathbb R^d$ is a bounded open set; $a_i$ is a $C^r$ function on $O_i'$; $\varphi_i$ is an isometry satisfying
    $$
    \varphi_i(\Gamma\cap U_i)=\big\{(\boldsymbol{x}',a_i(\boldsymbol{x}'))|\boldsymbol{x}'\in O_i'\big\},
    $$
    and
    $$
    \varphi_i(U_i)\subset O_i'\times\mathbb R.
    $$
    \item Choose nonnegative functions \(\zeta_i\in C_c^\infty(U_i)\) such that \(\sum_{i=1}^m\zeta_i^2=1\) in a neighborhood of \(\Gamma\), and set \(\xi_i=\zeta_i^2\).
\end{itemize}
We use the above chart notation in this subsection and the next. For any set \(A \subset \mathbb{R}^{d+1}\), we denote the indicator function of $A$ by $\mathbf{1}_{A}(\boldsymbol{x})$.

\begin{definition}
Let $f\in C^r(\Gamma)$. We first define its local representation as:
\begin{equation*}
    f_i(\boldsymbol{x}')=(\xi_i f)\circ\varphi_i^{-1}(\boldsymbol{x}',a_i(\boldsymbol{x}')).
\end{equation*}
For \(0<s\leq r\) and \(1\leq p<\infty\), we define the chart norm on \(\Gamma\) by
\begin{equation*}
    \|f\|^*_{W^{s, p}(\Gamma)} = \Big( \sum_{i=1}^m \|f_i\|^p_{W^{s, p}(O_i')}\Big)^{\frac{1}{p}}.
\end{equation*}
Sobolev spaces on \(\Gamma\) are then defined as the completion:
\begin{equation*}
    W^{s, p}(\Gamma)^* = \overline{C^r(\Gamma)}^{\|\cdot\|^*_{W^{s, p}(\Gamma)}}.
\end{equation*}
\end{definition}
The following theorem relates the intrinsic and extrinsic definitions. Its proof is discussed in \ref{subsec: equivalence of the definitions of Sobolev spaces}.

\begin{theorem}\label{thm: equivalence of the definitions of Sobolev spaces}
Let \(0<s\leq r\) and \(1\leq p<\infty\). Then
\begin{equation*}
    W^{s, p}(\Gamma)^* = W^{s, p}(\Gamma).
\end{equation*}
For any $f\in W^{s, p}(\Gamma)$, the norm equivalence holds:
\begin{equation*}
   \|f\|^*_{W^{s, p}(\Gamma)} \simeq \|f\|_{W^{s, p}(\Gamma)}.
\end{equation*}
\end{theorem}

We write \(H^s(\Gamma)=W^{s,2}(\Gamma)\) for \(0\leq s\leq r\).

\subsection{Sobolev trace and extension theorems}
The extrinsic formulas in Subsection~\ref{subsec: extrinsic formulation of differential operators} use extensions from \(\Gamma\) to the ambient space. A standard choice is to extend \(f\) constantly along the normal in a tubular neighborhood \(U_\epsilon(\Gamma)\) of \(\Gamma\),
\begin{equation}
    \label{eq: Constant Extension}
    \overline{f}\big( \boldsymbol{x} + t \boldsymbol{\nu}(\boldsymbol{x}) \big) = f( \boldsymbol{x} ),
\end{equation}
for \(\boldsymbol{x} \in \Gamma\) and \(|t| < \epsilon\). For a \(C^r\) hypersurface, the unit normal field \(\boldsymbol{\nu}\) is generally only \(C^{r-1}\). The normal coordinate map \(\Phi(\boldsymbol{x},t)=\boldsymbol{x}+t\boldsymbol{\nu}(\boldsymbol{x})\) and its inverse have the same regularity limitation. Thus, even for \(f\in C^r(\Gamma)\), the construction in~\eqref{eq: Constant Extension} directly guarantees only \(\overline{f}\in C^{r-1}(U_\epsilon(\Gamma))\).

Local graph coordinates retain the full \(C^r\) regularity of \(\Gamma\) and allow us to avoid this potential loss of a derivative. We first use these coordinates to establish the trace estimate.

\begin{theorem}\label{trace}
Let $F\in H^{s+ \frac{1}{2}}(U)$ with $s\in(0, r-\frac{1}{2}]$. Then $F$ has a trace $TF\in H^s(\Gamma)$ satisfying
\begin{equation}\label{trace estimate}
\|TF\|_{H^{s}(\Gamma)} \lesssim \|F\|_{H^{s+\frac{1}{2}}(U)}.
\end{equation}
\end{theorem}
\begin{proof}
By density, it suffices to prove~\eqref{trace estimate} for \(F\in C^\infty(\overline U)\) with \(TF=F|_\Gamma\). Set
\begin{equation*}
V_i(\boldsymbol{x})=V_i(\boldsymbol{x}', x_{d+1})=(\xi_i F)\circ\varphi_i^{-1}(\boldsymbol{x}',x_{d+1}+a_i(\boldsymbol{x}'))\mathbf{1}_{F_i},
\end{equation*}
where
\begin{equation}\label{def-Fi}
F_i=\big\{\boldsymbol{x}\in\mathbb{R}^{d+1}| (\boldsymbol{x}',x_{d+1}+a_i(\boldsymbol{x}')) \in \varphi_i(U_i)\big\}.
\end{equation}
The function $V_i$ belongs to $H^{s+\frac{1}{2}}(\mathbb R^{d+1})$ and satisfies
\begin{equation}\label{Vi-estimate}
\|V_i\|'_{H^{s+\frac{1}{2}}(\mathbb R^{d+1})}\leq C \|V_i\|_{H^{s+\frac{1}{2}}(\mathbb R^{d+1})}\leq C \|F\|_{H^{s+\frac{1}{2}}(U)},
\end{equation}
where \(\|\cdot\|'_{H^{s+\frac{1}{2}}(\mathbb R^{d+1})}\) denotes the Sobolev norm defined by the Fourier transform. By \cite[Theorem 4.12]{Demengel-2012-FunctionalSpacesTheory}, $V_i$ has a trace $TV_i\in H^{s}(\mathbb R^{d})$ on $\{x_{d+1}=0\}$. This trace has compact support in $O'_i$ and satisfies
\begin{equation}\label{TVi-estimate}
\|TV_i\|_{H^{s}(\mathbb R^{d})}\leq C\|TV_i\|'_{H^{s}(\mathbb R^{d})}\leq C\|V_i\|'_{H^{s+\frac{1}{2}}(\mathbb R^{d+1})}.
\end{equation}
Set $\tilde{v}(\boldsymbol{y})=\sum^m_{i=1}\tilde{TV}_i(\boldsymbol{y})$ for $\boldsymbol{y}\in\Gamma$, where, for $1\leq i\leq m$,
$$
\tilde{TV}_i(\boldsymbol{y})=TV_i((\varphi_i(\boldsymbol{y}))')\mathbf{1}_{\Gamma\cap U_i}(\boldsymbol{y}).
$$
For any $\boldsymbol{y}\in \Gamma$, we have
\begin{align*}
F(\boldsymbol{y})
    &=\sum^{m}_{i=1}(\xi_iF)\circ\varphi^{-1}_i((\varphi_i(\boldsymbol{y}))',0+a_i((\varphi_i(\boldsymbol{y}))'))\mathbf{1}_{\Gamma\cap U_i}(\boldsymbol{y})\\
    &=\sum^m_{i=1}TV_i((\varphi_i(\boldsymbol{y}))')\mathbf{1}_{\Gamma\cap U_i}(\boldsymbol{y})=\tilde{v}(\boldsymbol{y}).
\end{align*}
Thus $F$ has trace $TF=\tilde{v}$ on $\Gamma$. By \eqref{Vi-estimate} and \eqref{TVi-estimate},
\begin{align*}
\|TF\|_{H^s(\Gamma)}&\leq \sum^{m}_{i=1}\|\tilde{TV}_i\|_{H^{s}(\Gamma)}\leq C\sum^{m}_{i=1}\|TV_i\|_{H^{s}(\mathbb R^{d})}\\
&\leq C\sum^{m}_{i=1}\|V_i\|'_{H^{s+\frac{1}{2}}(\mathbb R^{d+1})}\leq C\|F\|_{H^{s+\frac{1}{2}}(U)}.
\end{align*}

\end{proof}

To construct the extension, we flatten \(\Gamma\) in local graph coordinates, apply the standard Sobolev extension theorem on the hyperplane \(\{x_{d+1}=0\}\), and combine the local extensions using a partition of unity. For \(0<s\leq r-\tfrac12\), this gives an extension in \(H^{s+\frac12}(U)\) for every \(f\in H^s(\Gamma)\) without requiring additional regularity of the unit normal. In particular, data in \(H^{r-\frac12}(\Gamma)\) admit an \(H^r(U)\) extension. The gain of half a derivative offsets the loss in the trace estimate of Theorem~\ref{trace} when we transfer the neural network approximation estimate from \(U\) to \(\Gamma\) in Theorem~\ref{thm: Approximation Theorem}.

\begin{theorem}\label{extension}
Let $f\in H^s(\Gamma)$ with $s\in(0, r-\frac{1}{2}]$. Then there is an extension $\overline{f} \in H^{s+\frac{1}{2}}(U)$ with trace $T\overline{f}=f$ on $\Gamma$ and
\begin{equation}\label{extension estimate}
\|f\|_{H^s(\Gamma)} \simeq \|\overline{f}\|_{H^{s+\frac{1}{2}}(U)}.
\end{equation}
\end{theorem}
\begin{proof}
For $1\leq i\leq m$ and $\boldsymbol{x}'\in\mathbb R^d$, set
$$
v_i(\boldsymbol{x}')=(\sqrt{\xi_i} f)\circ\varphi_i^{-1}(\boldsymbol{x}',a_i(\boldsymbol{x}'))\mathbf{1}_{O'_i}(\boldsymbol{x}').
$$
The function $v_i$ belongs to $H^s(\mathbb{R}^{d})$ and satisfies
\begin{equation}\label{estimate-vi}
\|v_i\|_{ H^s(\mathbb{R}^{d})}\leq C\|f\|_{H^s(\Gamma)}.
\end{equation}
By \cite[Theorem 4.12]{Demengel-2012-FunctionalSpacesTheory}, $v_i$ admits an extension $\tilde{V}_i\in H^{s+\frac{1}{2}}(\mathbb{R}^{d+1})$ with trace $T\tilde{V}_i=v_i$ on $\{x_{d+1}=0\}$ and
\begin{equation}\label{tilde-Vi-estimate}
\|\tilde{V}_i\|_{H^{s+\frac{1}{2}}(\mathbb{R}^{d+1})}\leq C\|\tilde{V}_i\|'_{H^{s+\frac{1}{2}}(\mathbb{R}^{d+1})}\leq C\|v_i\|'_{H^s(\mathbb{R}^{d})}\leq C\|v_i\|_{H^s(\mathbb{R}^{d})}.
\end{equation}
For $\boldsymbol{x}\in\mathbb R^{d+1}$, set $V_i(\boldsymbol{x})=\sqrt{\xi_i}\circ \varphi^{-1}_i(\boldsymbol{x}',x_{d+1}+a_i(\boldsymbol{x}')) \tilde{V}_i(\boldsymbol{x})\mathbf{1}_{F_i}(\boldsymbol{x})$, with $F_i$ as in \eqref{def-Fi}. Then $V_i\in H^{s+\frac{1}{2}}(\mathbb{R}^{d+1})$ and
\begin{equation}\label{Vi-estimate-extension}
 \|V_i\|_{H^{s+\frac{1}{2}}(\mathbb{R}^{d+1})}\leq C\|\tilde{V}_i\|_{H^{s+\frac{1}{2}}(\mathbb{R}^{d+1})}\leq C\|v_i\|_{H^s(\mathbb{R}^{d})}.
\end{equation}
For $\boldsymbol{y}\in U$, set
\begin{equation}\label{refined extension}
    \overline{f}(\boldsymbol{y})=\sum^m_{i=1}V_i((\varphi_i(\boldsymbol{y}))',(\varphi_i(\boldsymbol{y}))_{d+1}-a_i((\varphi_i(\boldsymbol{y}))'))\mathbf1_{U_i}(\boldsymbol{y}).
\end{equation}
This gives $\overline{f}\in H^{s+\frac{1}{2}}(U)$. The trace formula extends from smooth $\tilde V_i$ by density and continuity. Thus, for a.e. $\boldsymbol{y}\in\Gamma$,
\begin{align*}
\overline{f}(\boldsymbol{y})&=\sum^m_{i=1}\sqrt{\xi_i}\circ \varphi^{-1}_i((\varphi_i(\boldsymbol{y}))',(\varphi_i(\boldsymbol{y}))_{d+1})\tilde{V}_i((\varphi_i(\boldsymbol{y}))',0)\mathbf1_{U_i}(\boldsymbol{y})\\
&=\sum^m_{i=1}\sqrt{\xi_i}(\boldsymbol{y})v_i((\varphi_i(\boldsymbol{y}))')=\sum^m_{i=1}\xi_i(\boldsymbol{y})f(\boldsymbol{y})=f(\boldsymbol{y}).
\end{align*}
Thus $\overline{f}$ has trace $T\overline{f}=f$ on $\Gamma$. By \eqref{estimate-vi} and \eqref{Vi-estimate-extension},
$$
\|\overline{f}\|_{H^{s+\frac{1}{2}}(U)}\lesssim \sum^m_{i=1} \|V_i\|_{H^{s+\frac{1}{2}}(\mathbb{R}^{d+1})}\leq  C\sum^m_{i=1}\|v_i\|_{H^s(\mathbb{R}^{d})} \leq C\|f\|_{H^s(\Gamma)}.
$$
Combining this with Eq. \eqref{trace estimate}, we obtain Eq. \eqref{extension estimate}.

\end{proof}

\subsection{Approximation and collocation error estimates}

We first estimate the best approximation error for fixed basis parameters. We then use this result to derive a collocation error estimate that accounts for the random sampling of both the basis parameters and the collocation points. The covering radius measures how densely the fixed parameters cover the parameter sphere \cite{Brauchart-2015-CoveringSpheresSpherical}.

\begin{definition}
    The \textbf{covering radius} of \(\{\boldsymbol{\theta}_j^*\}_{j=1}^n\subset\mathbb{S}^{d+1}\) is
    \begin{equation*}
        h = \max_{\boldsymbol{\theta} \in \mathbb{S}^{d+1}} \min_{1 \leq j \leq n} \arccos(\boldsymbol{\theta}\cdot \boldsymbol{\theta}_j^*).
    \end{equation*}
    The parameters are \textbf{well-distributed} if \(h\lesssim n^{-1/(d+1)}\).
\end{definition}

We use the trace and extension theorems to transfer an approximation estimate from the ambient space to \(\Gamma\).

\begin{theorem}\label{thm: Approximation Theorem}
Let \(n,k\in\mathbb{N}_+\) and let \(\{\boldsymbol{\theta}_j^*\}_{j=1}^n\subset\mathbb{S}^{d+1}\) have covering radius \(h\). Suppose \(m\leq k+\tfrac{d+1}{2}\leq r-\tfrac12\) and \(0<s\leq \min\{k-\tfrac12,m\}\).
For each \(u\in H^m(\Gamma)\), there is a constant \(M\simeq h^{m-(k+\frac{d+1}{2})}\|u\|_{H^m(\Gamma)}\) such that
\[
    \inf_{u_n\in L_{n,M}^k}\|u-u_n\|_{H^s(\Gamma)}
    \lesssim h^{m-s}\|u\|_{H^m(\Gamma)}.
\]
In particular, if \(m=k+\tfrac{d+1}{2}\) and the parameters are well-distributed, we can take \(M\simeq\|u\|_{H^{k+\frac{d+1}{2}}(\Gamma)}\) and obtain
\begin{equation}\label{eq: approximation convergence rate}
    \inf_{u_n\in L_{n,M}^k}\|u-u_n\|_{H^s(\Gamma)}
    \lesssim n^{-\frac12-\frac{k-s}{d+1}}\|u\|_{H^{k+\frac{d+1}{2}}(\Gamma)}.
\end{equation}
The constants are independent of \(n\), \(\{\boldsymbol{\theta}_j^*\}_{j=1}^n\), and \(u\). 
\end{theorem}

\begin{proof}
By Theorem~\ref{extension}, \(u\) admits an extension \(\overline u\in H^{m+\frac12}(U)\) with trace \(u\) and \(\|\overline u\|_{H^{m+\frac12}(U)}\simeq\|u\|_{H^m(\Gamma)}\). For each admissible coefficient vector, we use \(u_n\) for the network on \(U\) and for its restriction to \(\Gamma\). The trace estimate in Theorem~\ref{trace} gives
\[
    \inf_{u_n\in L_{n,M}^k}\|u-u_n\|_{H^s(\Gamma)}
    \lesssim \inf_{u_n\in L_{n,M}^k}\|\overline u-u_n\|_{H^{s+\frac12}(U)},
\]
where both infima range over the same coefficient vectors with \(\|\boldsymbol{a}\|_2\leq M/\sqrt n\).

Apply the ambient approximation estimate of X.~Liu et al.~\cite[Theorem 2.2, Eq.~(2.13)]{Liu-2025-IntegralRepresentationsSobolev} with \(\Omega=U\), ambient dimension \(d+1\), and Sobolev orders \(m+\tfrac12\) and \(s+\tfrac12\). It gives
\[
    M\simeq h^{m-(k+\frac{d+1}{2})}\|\overline u\|_{H^{m+\frac12}(U)}
      \simeq h^{m-(k+\frac{d+1}{2})}\|u\|_{H^m(\Gamma)}
\]
and the bound
\[
    \inf_{u_n\in L_{n,M}^k}\|\overline u-u_n\|_{H^{s+\frac12}(U)}
    \lesssim h^{m-s}\|\overline u\|_{H^{m+\frac12}(U)}
    \lesssim h^{m-s}\|u\|_{H^m(\Gamma)}.
\]
Combining this bound with the trace inequality gives the best approximation estimate on \(\Gamma\).

When \(m=k+\tfrac{d+1}{2}\), the factor involving \(h\) in \(M\) is one. If the parameters are well-distributed, substituting \(h\lesssim n^{-1/(d+1)}\) into \(h^{m-s}\) gives \eqref{eq: approximation convergence rate}.
\end{proof}

\begin{remark}
Let \(0\leq s<m\leq r\). Consider approximation in \(H^s(\Gamma)\) by basis functions that are uniformly bounded in \(H^s(\Gamma)\) and fixed independently of the target \(u\), with the coefficient constraint \(\|\boldsymbol{a}\|_2\leq M/\sqrt{n}\) and \(M\simeq\|u\|_{H^m(\Gamma)}\). As shown in \ref{app: metric entropy}, an error estimate of order \(n^{-\alpha}\|u\|_{H^m(\Gamma)}\) for all \(u\in H^m(\Gamma)\), with a constant independent of \(u\) and \(n\), requires \(\alpha\leq(m-s)/d\).

For \(m=k+\tfrac{d+1}{2}\) and well-distributed basis parameters, \eqref{eq: approximation convergence rate} gives the exponent \((m-s)/(d+1)\). Its ratio to the upper bound \((m-s)/d\) is \(d/(d+1)\), which tends to one as \(d\to\infty\).
\end{remark}

\begin{assumption}\label{asm:operatorL}
The operator \(\mathcal{L}_\Gamma\) in \eqref{pde: manifold pde} satisfies the following conditions.
\begin{enumerate}
    \item \(\mathcal{L}_\Gamma\) is a linear differential operator.
    \item The kernel of \(\mathcal{L}_\Gamma\) consists exactly of the constant functions on \(\Gamma\). For some \(m\geq 0\), the estimate
    \[
        \|u\|_{H^m(\Gamma)}\lesssim\|\mathcal{L}_\Gamma u\|_{L^2(\Gamma)}
    \]
    holds for all \(u\in H^m(\Gamma)\) with \(\mathcal{L}_\Gamma u\in L^2(\Gamma)\) and \(\int_\Gamma u\,\operatorname{d}A=0\).
    \item For some \(s\geq0\) and every \(u\in H^s(\Gamma)\),
    \[
        \|\mathcal{L}_\Gamma u\|_{L^2(\Gamma)}\lesssim \|u\|_{H^s(\Gamma)}.
    \]
    \item For the basis functions \(\phi\) in Definition~\ref{def: neural network basis},
    \[
        \|\mathcal{L}_\Gamma\phi\|_{L^\infty(\Gamma)}\leq C(k,\Gamma,\mathcal{L}_\Gamma)
    \]
    uniformly in \(\boldsymbol{\theta}^*\in\mathbb{S}^{d+1}\).
\end{enumerate}
\end{assumption}

Theorems~\ref{thm: second-order linear elliptic operator} and \ref{thm: second-order Beltrami-Laplace operator} in the appendix verify these conditions for the second-order and biharmonic examples.

We use Rademacher complexity \cite{Bartlett-2002-RademacherGaussianComplexities} to bound the error from sampling the residual.

\begin{definition}\label{def: rademacher complexity}
    Let \(\{\boldsymbol{x}_i\}_{i=1}^N\) be independent samples from \(\mathcal{P}_\Gamma\). Let \(\{\epsilon_i\}_{i=1}^N\) be independent random signs, taking the values \(1\) and \(-1\) with equal probability, independently of the samples. For a class \(\mathcal{F}\) of functions on \(\Gamma\), the empirical and expected Rademacher complexities are
    \[
        \hat{\mathcal{R}}_N(\mathcal{F}) =
        \mathbb{E}_{\epsilon_i}\left[\sup_{g\in\mathcal{F}}
        \left|\frac{1}{N}\sum_{i=1}^N\epsilon_i g(\boldsymbol{x}_i)\right|\right],
        \qquad
        \mathcal{R}_N(\mathcal{F}) =
        \mathbb{E}_{\boldsymbol{x}_i}\big[\hat{\mathcal{R}}_N(\mathcal{F})\big].
    \]
\end{definition}

For fixed \(f\in L^\infty(\Gamma)\) and fixed basis parameters, Theorem~\ref{thm: Rademacher} bounds the complexity of
\[
    \mathcal{F}=\big\{(\mathcal{L}_\Gamma u_n-f)^2\mid u_n\in L_{n,M}^k\big\}.
\]

\begin{theorem}\label{thm: biharmonic problem error estimate}
Suppose that \(\mathcal{L}_\Gamma\) satisfies Assumption~\ref{asm:operatorL} with \(s>0\), and let \(u\in H^{k+\frac{d+1}{2}}(\Gamma)\) solve \eqref{pde: manifold pde} with \(f\in L^\infty(\Gamma)\) and \(\int_\Gamma u\,\operatorname{d}A=0\). Assume \(\max\{m,s\}\leq k-\tfrac12\leq r-\tfrac{d+3}{2}\).
Draw the basis parameters and collocation points as in Section~\ref{Mathematical theory}. There is a deterministic choice \(M\simeq\|u\|_{H^{k+\frac{d+1}{2}}(\Gamma)}\) such that the centered approximation \(\hat u_{n,N}\) in \eqref{eq: centered collocation solution} satisfies
\begin{equation}\label{eq: error estimate}
    \mathbb{E}\bigl[\|u-\hat u_{n,N}\|_{H^m(\Gamma)}\bigr]
    \lesssim
    \left[N^{-\frac14}+\left(\frac{\log n}{n}\right)^{\frac12+\frac{k-s}{d+1}}\right]
    \bigl(\|u\|_{H^{k+\frac{d+1}{2}}(\Gamma)}+\|f\|_{L^\infty(\Gamma)}\bigr).
\end{equation}
The expectation is over both samples. The constants are independent of \(n\), \(N\), \(u\), and \(f\). If \(N\geq n^2\), the right-hand side is bounded by \(C n^{-1/2}\bigl(\|u\|_{H^{k+\frac{d+1}{2}}(\Gamma)}+\|f\|_{L^\infty(\Gamma)}\bigr)\).
\end{theorem}

\begin{proof}
Before sampling, choose \(M\simeq\|u\|_{H^{k+\frac{d+1}{2}}(\Gamma)}\) as in Theorem~\ref{thm: Approximation Theorem} with input regularity \(k+\tfrac{d+1}{2}\). Choose a best approximation
\[
    u_n^*\in\operatorname*{arg\,min}_{u_n\in L_{n,M}^k}\|u-u_n\|_{H^s(\Gamma)}.
\]

By the trace estimate, the basis functions belong to \(H^{k-\frac12}(\Gamma)\). The difference \(u-\hat u_{n,N}\) therefore belongs to \(H^m(\Gamma)\cap H^s(\Gamma)\) and has zero mean. Assumption~\ref{asm:operatorL} gives the stability estimate and ensures \(\mathcal{L}_\Gamma 1=0\). Thus
\[
\begin{aligned}
    \|u-\hat u_{n,N}\|_{H^m(\Gamma)}^2
    &\lesssim \int_\Gamma |\mathcal{L}_\Gamma(u-\hat u_{n,N})|^2\,\operatorname{d}A\\
    &= \int_\Gamma |\mathcal{L}_\Gamma(u-u_{n,N})|^2\,\operatorname{d}A
     = \mathcal{J}(u_{n,N})\\
    &= \underbrace{\mathcal{J}(u_{n,N})-\mathcal{J}_N(u_{n,N})}_{(1)}
     + \underbrace{\mathcal{J}_N(u_{n,N})-\mathcal{J}_N(u_n^*)}_{(2)}\\
    &\quad + \underbrace{\mathcal{J}_N(u_n^*)-\mathcal{J}(u_n^*)}_{(3)}
     + \underbrace{\mathcal{J}(u_n^*)}_{(4)}.
\end{aligned}
\]
Since \(u_{n,N}\) minimizes \(\mathcal{J}_N\) over \(L_{n,M}^k\), term (2) is nonpositive. It follows that
\[
\begin{aligned}
    \|u-\hat u_{n,N}\|_{H^m(\Gamma)}^2
    &\lesssim |\mathcal{J}(u_{n,N})-\mathcal{J}_N(u_{n,N})|
     + |\mathcal{J}_N(u_n^*)-\mathcal{J}(u_n^*)|
     + \mathcal{J}(u_n^*).
\end{aligned}
\]
Taking square roots and expectations and applying Jensen's inequality to the sampling terms gives
\[
\begin{aligned}
    \mathbb{E}\big[\|u-\hat u_{n,N}\|_{H^m(\Gamma)}\big]
    &\lesssim
    \Big(\mathbb{E}|\mathcal{J}(u_{n,N})-\mathcal{J}_N(u_{n,N})|
      +\mathbb{E}|\mathcal{J}_N(u_n^*)-\mathcal{J}(u_n^*)|\Big)^{1/2}
      + \mathbb{E}\big[\mathcal{J}(u_n^*)^{1/2}\big]\\
    &\lesssim \left(\mathbb{E}\left[\sup_{u_n\in L_{n,M}^k}
       |\mathcal{J}(u_n)-\mathcal{J}_N(u_n)|\right]\right)^{1/2}
      + \mathbb{E}\big[\mathcal{J}(u_n^*)^{1/2}\big].
\end{aligned}
\]

To estimate the sampling term, first fix the basis parameters. The collocation points are then independent samples from \(\mathcal{P}_\Gamma\). For the fixed right-hand side \(f\), symmetrization \cite[Proposition 4.11]{Wainwright-2019-HighDimensionalStatistics} and Theorem~\ref{thm: Rademacher} give
\[
\begin{aligned}
    &\mathbb{E}\left[\sup_{u_n\in L_{n,M}^k}
        |\mathcal{J}(u_n)-\mathcal{J}_N(u_n)|\right]\\
    &\quad=|\Gamma|\,\mathbb{E}_{\boldsymbol{\theta}}\mathbb{E}_{\boldsymbol{x}_i}
      \left[\sup_{u_n\in L_{n,M}^k}
      \left|\mathbb{E}_{\boldsymbol{x}}|\mathcal{L}_\Gamma u_n(\boldsymbol{x})-f(\boldsymbol{x})|^2
       -\frac{1}{N}\sum_{i=1}^N|\mathcal{L}_\Gamma u_n(\boldsymbol{x}_i)-f(\boldsymbol{x}_i)|^2
      \right|\right]\\
    &\quad\lesssim |\Gamma|\,\mathbb{E}_{\boldsymbol{\theta}}\big[\mathcal{R}_N(\mathcal{F})\big]
      \lesssim (M+\|f\|_{L^\infty(\Gamma)})^2N^{-\frac12}.
\end{aligned}
\]
Here \(\mathbb{E}_{\boldsymbol{\theta}}\) averages over the basis parameters. Taking the square root and using \(M\simeq\|u\|_{H^{k+\frac{d+1}{2}}(\Gamma)}\) gives the sampling term in \eqref{eq: error estimate}.

For the approximation term, Theorem~\ref{thm: Approximation Theorem} gives
\[
    \|u-u_n^*\|_{H^s(\Gamma)}
    =\inf_{u_n\in L_{n,M}^k}\|u-u_n\|_{H^s(\Gamma)}
    \lesssim h^{k+\frac{d+1}{2}-s}\|u\|_{H^{k+\frac{d+1}{2}}(\Gamma)}.
\]
For independent uniform samples on \(\mathbb{S}^{d+1}\), the covering-radius estimate \cite[proof of Theorem 6.2]{Liu-2025-IntegralRepresentationsSobolev} gives
\[
    h\lesssim \left(\frac{\log(n/\delta)}{n}\right)^{1/(d+1)}
\]
with probability at least \(1-\delta\). Take \(\delta=n^{-\frac12-\frac{k-s}{d+1}}\), so \(\log(n/\delta)\simeq\log n\). On the complementary event, \(0\in L_{n,M}^k\) bounds the best approximation error by \(\|u\|_{H^s(\Gamma)}\). Taking the expectation over the basis parameters gives
\begin{equation}\label{eq: random constrained approximation}
    \mathbb{E}\big[\|u-u_n^*\|_{H^s(\Gamma)}\big]
    \lesssim \left(\frac{\log n}{n}\right)^{\frac12+\frac{k-s}{d+1}}
             \|u\|_{H^{k+\frac{d+1}{2}}(\Gamma)}.
\end{equation}
By the continuity estimate in Assumption~\ref{asm:operatorL}, we obtain
\[
\begin{aligned}
    \mathbb{E}\big[\mathcal{J}(u_n^*)^{1/2}\big]
    &=\mathbb{E}\big[\|\mathcal{L}_\Gamma(u_n^*-u)\|_{L^2(\Gamma)}\big]\\
    &\lesssim \mathbb{E}\big[\|u-u_n^*\|_{H^s(\Gamma)}\big]\\
    &\lesssim \left(\frac{\log n}{n}\right)^{\frac12+\frac{k-s}{d+1}}
        \|u\|_{H^{k+\frac{d+1}{2}}(\Gamma)}.
\end{aligned}
\]
Combining the two bounds gives \eqref{eq: error estimate}. If \(N\geq n^2\), the stated simplification follows from \(k-s\geq\tfrac12\).
\end{proof}

\section{Numerical experiment}
\label{sec: numerical experiment}
\begingroup
\setlength{\abovedisplayskip}{6pt plus 2pt minus 2pt}
\setlength{\belowdisplayskip}{\abovedisplayskip}
\setlength{\intextsep}{7pt plus 2pt minus 2pt}
\setlength{\abovecaptionskip}{6pt}

We apply the neural network basis method to a second-order diffusion--advection problem on the torus with major radius \(3/4\) and minor radius \(1/4\),
\[
    \Gamma=\left\{(x,y,z)\in\mathbb{R}^3:
    \left(\sqrt{x^2+y^2}-\tfrac34\right)^2+z^2=\tfrac1{16}\right\}.
\]
With \(\boldsymbol{\beta}=(-y,x,0)^\intercal\), the equation is
\[
    \mathcal{L}_\Gamma u=-\Delta_\Gamma u+\boldsymbol{\beta}\cdot\nabla_\Gamma u=f,
    \qquad \int_\Gamma u\,\operatorname{d}A=0.
\]
Theorem~\ref{thm: second-order linear elliptic operator} applies with \((a_{ij})=I\), \((a_i)=-\boldsymbol{\beta}/2\), \((b_i)=\boldsymbol{\beta}/2\), and \(c=0\) in \eqref{eq: second-order linear elliptic operator}. We prescribe the exact solution \(u_\ast\) and obtain the source \(f\) from the operator,
\[
    u_\ast(x,y,z)=x^2y+\mathrm{e}^x\sin(4z),
    \qquad f=\mathcal{L}_\Gamma u_\ast.
\]
The two terms in \(u_\ast\) are odd under reflection across \(y=0\) and \(z=0\), respectively, so \(u_\ast\) has zero surface mean.

For \(n=100,200,\ldots,1000\), we use the first \(n\) \(\operatorname{ReLU}^{10}\) basis functions from a single set of \(1000\) parameters drawn independently and uniformly from \(\mathbb{S}^3\). For every \(n\), we use the same \(N=2500\) collocation points and \(N_{\mathrm{test}}=5000\) test points. The two sets are independent samples from the normalized surface area measure and are drawn independently of the basis parameters.

The coefficient bound \(M\) in Theorem~\ref{thm: biharmonic problem error estimate} depends on the exact solution and is generally unavailable in practice. We therefore leave the output coefficients \(\boldsymbol{a}\in\mathbb{R}^n\) unrestricted and minimize \(\|\boldsymbol{A}\boldsymbol{a}-\boldsymbol{b}\|_2^2\), with \(\boldsymbol{A}\) and \(\boldsymbol{b}\) as in \eqref{eq: least squares optimization}. We use NumPy's SVD-based least-squares solver with its default rank threshold. After subtracting the surface mean as in \eqref{eq: centered collocation solution}, we denote the approximation by \(\hat u\).

Let \(\{\boldsymbol{y}_i\}_{i=1}^{N_{\mathrm{test}}}\) be the test points and set \(e=\hat u-u_\ast\). We estimate the relative \(L^2(\Gamma)\) and \(H^2(\Gamma)\) errors by \(E_0\) and \(E_2\), respectively, where
\[
    E_q=
    \left(
        \frac{\displaystyle\sum\nolimits_{i=1}^{N_{\mathrm{test}}}\sum\nolimits_{\ell=0}^{q}
            \|e^{(\ell)}(\boldsymbol{y}_i)\|_2^2}
        {\displaystyle\sum\nolimits_{i=1}^{N_{\mathrm{test}}}\sum\nolimits_{\ell=0}^{q}
            \|u_\ast^{(\ell)}(\boldsymbol{y}_i)\|_2^2}
    \right)^{1/2},
    \qquad q\in\{0,2\}.
\]
Here \(v^{(\ell)}\) collects the ordered tangential derivatives of order \(\ell\), as in Section~\ref{sec: Theoretical analysis}. For \(n=1000\), Table~\ref{tab: torus collocation errors} reports \(E_0\), \(E_2\), the maximum absolute solution error, and the discrete relative \(L^2\) residual on the test points. The residual is normalized by the discrete \(L^2\) norm of \(f\) on those points. Figure~\ref{fig: torus fields} shows the numerical solution, exact solution, and pointwise absolute error on the torus.

\begin{table}[htbp]
    \centering
    \caption{Errors on 5000 independent test points for the torus experiment with 1000 basis functions and 2500 collocation points.}
    \label{tab: torus collocation errors}
    \begin{tabular}{lc}
        \hline
        Quantity & Value \\
        \hline
        Relative \(L^2\) solution error & \(6.20\times 10^{-10}\) \\
        Relative \(H^2\) solution error & \(2.47\times 10^{-9}\) \\
        Maximum absolute solution error & \(2.08\times 10^{-9}\) \\
        Relative \(L^2\) residual & \(3.21\times 10^{-9}\) \\
        \hline
    \end{tabular}
\end{table}

\begin{figure}[!htbp]
    \centering
    \includegraphics[width=.96\linewidth]{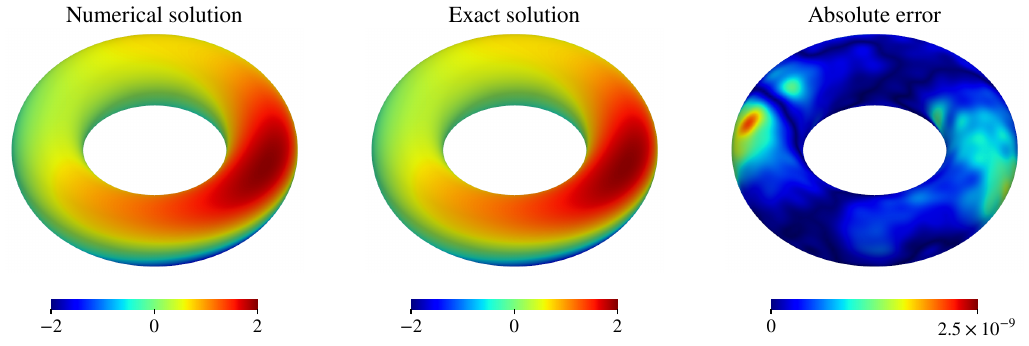}
    \caption{Numerical solution (left), exact solution (center), and pointwise absolute error (right) on the torus for \(n=1000\). The two solution panels use the same color scale.}
    \label{fig: torus fields}
\end{figure}

Figure~\ref{fig: torus convergence} plots \(E_0\) and \(E_2\) against \(n\) with a logarithmic error axis. In this run, both errors decrease across the tested values of \(n\) and first fall below \(10^{-8}\) at \(n=800\).

\begin{figure}[!htbp]
    \centering
    \includegraphics[width=.65\linewidth]{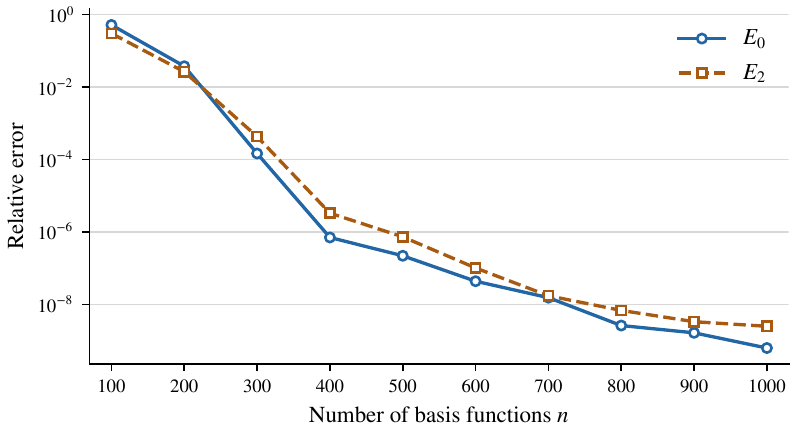}
    \caption{Relative \(L^2\) error \(E_0\) and relative \(H^2\) error \(E_2\) on the torus as the number of basis functions increases. Both errors are evaluated on the same test points for every \(n\).}
    \label{fig: torus convergence}
\end{figure}

\FloatBarrier
\endgroup

\section{Conclusion}

We proposed a neural network basis method for linear elliptic problems on compact, connected hypersurfaces without boundary. We sample and fix the parameters of the \(\operatorname{ReLU}^k\) basis functions, use extrinsic formulas to evaluate the surface differential operator on these functions, and determine the output coefficients by least-squares minimization of the sampled PDE residual. With a bound on the output coefficients, we derived Sobolev error estimates for best approximation in the finite neuron spaces and for the collocation solution. The latter estimate quantifies how the expected solution error depends on the numbers of basis functions and collocation points. For well-distributed basis parameters, the approximation exponent is asymptotically optimal as \(d\to\infty\), with ratio \(d/(d+1)\) to the optimal exponent. The numerical experiment showed high accuracy and rapid convergence of the proposed method.

In future work, we plan to develop approximation estimates for the neural network basis directly on \(\Gamma\), using the geometry of the hypersurface and its Sobolev spaces. We expect that this approach can attain the optimal rate \(n^{-(m-s)/d}\) for approximating functions in \(H^m(\Gamma)\) in the \(H^s(\Gamma)\) norm by fixed \(n\)-dimensional spaces.

\appendix
\renewcommand{\thetheorem}{\Alph{section}.\arabic{theorem}}
\section{Supporting results}

This section provides several supporting theorems for the main results of this paper.

\subsection{Metric entropy and convergence rates}
\label{app: metric entropy}

Let \(d\geq1\) and \(0\leq s\leq m\leq r\). For each \(n\), fix \(\varphi_1,\ldots,\varphi_n\in H^s(\Gamma)\) with \(\|\varphi_i\|_{H^s(\Gamma)}\leq C\) uniformly in \(i\) and \(n\). For \(M\geq0\), define
\begin{equation*}
    \Sigma^s_{n,M} = \Big\{\sum_{i=1}^n a_i\varphi_i\ \Big|\ \|\boldsymbol{a}\|_2\leq \frac{M}{\sqrt{n}}\Big\}.
\end{equation*}
Let \(X\) be a normed linear space. We denote the closed ball of radius $\delta$ centered at the origin as
\[
B_\delta(X) = \{x \in X \mid \|x\| \leq \delta\}.
\]
For a subset \(A \subset X\), the \textbf{metric entropy} \cite{Siegel-2024-SharpBoundsApproximation} is defined as
\begin{equation}\label{eq: metric entropy}
    \epsilon_n(A)_X = \inf\bigl\{\epsilon > 0 \bigm| A \text{ can be covered by } 2^n \text{ balls of radius } \epsilon\bigr\}.
\end{equation}
The following covering argument relates the convergence rate of best approximation to metric entropy, as in \cite[Theorem 10]{Siegel-2024-SharpBoundsApproximation}.

\begin{theorem}\label{thm: metric entropy and convergence rate}
Let \(\alpha>0\). Suppose that for each \(f\in H^m(\Gamma)\), there is a constant \(M\simeq\|f\|_{H^m(\Gamma)}\) such that
\[
\inf_{f_n\in\Sigma^s_{n,M}}\|f-f_n\|_{H^s(\Gamma)}
\lesssim n^{-\alpha}\|f\|_{H^m(\Gamma)}.
\]
Then
\[
\epsilon_n\Bigl(B_1\bigl(H^m(\Gamma)\bigr)\Bigr)_{H^s(\Gamma)} \lesssim \left(\frac{n}{\log_2 n}\right)^{-\alpha}.
\]
All implied constants are independent of \(f\) and \(n\).
\end{theorem}

\begin{proof}
For \(f\in B_1(H^m(\Gamma))\), the bound \(M\lesssim\|f\|_{H^m(\Gamma)}\) gives \(M\leq M_0\) for a common constant \(M_0\). By the approximation hypothesis we can therefore choose \(f_n\in\Sigma^s_{n,M_0}\) such that
\[
    \|f-f_n\|_{H^s(\Gamma)}\leq C_0 n^{-\alpha}.
\]

Let \(V_n=\operatorname{span}\{\varphi_1,\ldots,\varphi_n\}\) with the \(H^s(\Gamma)\) norm. For \(g=\sum_{i=1}^n a_i\varphi_i\in\Sigma^s_{n,M_0}\), the uniform bound on the \(\varphi_i\) and the Cauchy--Schwarz inequality give
\[
    \|g\|_{H^s(\Gamma)}
    \leq C\|\boldsymbol{a}\|_1
    \leq C\sqrt{n}\,\|\boldsymbol{a}\|_2
    \leq CM_0.
\]
Set \(\rho=n^{-\alpha}\) and take a maximal \(\rho\)-separated set \(g_1,\ldots,g_{K_n}\) in \(\Sigma^s_{n,M_0}\). By maximality, the balls of radius \(\rho\) centered at these points cover \(\Sigma^s_{n,M_0}\). The open balls of radius \(\rho/2\) about the same centers are pairwise disjoint and lie in \(B_{CM_0+\rho/2}(V_n)\). Comparing their volumes in \(V_n\) yields
\[
    K_n\leq (1+2CM_0 n^\alpha)^n.
\]

For every \(f\in B_1(H^m(\Gamma))\), choose \(g_i\) within distance \(\rho\) of its approximant \(f_n\). Then
\[
    \|f-g_i\|_{H^s(\Gamma)}
    \leq \|f-f_n\|_{H^s(\Gamma)}+\|f_n-g_i\|_{H^s(\Gamma)}
    \leq (C_0+1)n^{-\alpha}.
\]
Thus the same centers cover the Sobolev unit ball at radius \((C_0+1)n^{-\alpha}\). Since \(\log_2 K_n\lesssim n\log_2(1+n)\), choosing \(n=\lfloor c j/\log_2 j\rfloor\) with \(c>0\) sufficiently small gives \(K_n\leq 2^j\). By the definition of metric entropy,
\[
    \epsilon_j\Bigl(B_1\bigl(H^m(\Gamma)\bigr)\Bigr)_{H^s(\Gamma)}
    \leq (C_0+1)n^{-\alpha}
    \lesssim \left(\frac{j}{\log_2 j}\right)^{-\alpha}. \qedhere
\]
\end{proof}

For the entropy lower bound, order the eigenvalues of \(-\Delta_\Gamma\) with multiplicity as
\[
    0 = \lambda_1 \leq \lambda_2 \leq \lambda_3 \leq \dots.
\]
Let \(\{u_j\}_{j\geq1}\) be a corresponding orthonormal eigenbasis of \(L^2(\Gamma)\). For \(f=\sum_{j=1}^\infty a_j u_j\in H^s(\Gamma)\) with \(0\leq s\leq r\), the spectral characterization of the Sobolev norm gives
\[
    \|f\|_{H^s(\Gamma)} \simeq \bigg(\sum_{j=1}^\infty |a_j|^2 (1+\lambda_j)^s\bigg)^{\frac12}.
\]
See \cite[Theorem~3(a)--(b)]{DeVito-2021-ReproducingKernelHilbert} and \cite[Eq.~(22)]{Rosa-2023-PosteriorContractionRates} for the spectral formulation.

The eigenvalues satisfy the Weyl estimate \cite[Corollary~9.35]{Borthwick-2020-SpectralTheoryBasic}
\[
    \lambda_n \simeq n^{\frac{2}{d}}.
\]

\begin{theorem}\label{thm: metric entropy}
\[
\epsilon_n\Bigl(B_1\bigl(H^m(\Gamma)\bigr)\Bigr)_{H^s(\Gamma)} \gtrsim n^{-\frac{m-s}{d}}.
\]
\end{theorem}

\begin{proof}
    For any \( f = \sum_{j=1}^\infty a_j u_j \in H^s(\Gamma) \), the norm satisfies the equivalence
\[
 \frac{1}{C} \Big( \sum_{j=1}^\infty |a_j|^2 (1+\lambda_j)^s \Big)^{\frac{1}{2}} \leq \|f\|_{H^s(\Gamma)} \leq C \Big( \sum_{j=1}^\infty |a_j|^2 (1+\lambda_j)^s \Big)^{\frac{1}{2}}.
\]
We define the subset
\[
B_{\frac{1}{C}}^n\bigl(H^m(\Gamma)\bigr) = \bigg\{ \sum_{j=1}^n a_j u_j \,\Big|\, \sum_{j=1}^n |a_j|^2 (1+\lambda_j)^m \leq \frac{1}{C^2} \bigg\} \subset B_1\bigl(H^m(\Gamma)\bigr).
\]
Suppose \( B_1\bigl(H^m(\Gamma)\bigr) \) can be covered by \( 2^n \) balls in \( H^s(\Gamma) \) of radius \( \epsilon \), with centers \( \{f^i\}_{i=1}^{2^n} \), where \( f^i = \sum_{j=1}^\infty a_j^i u_j \). For any \( f = \sum_{j=1}^n a_j u_j \in B_{\frac{1}{C}}^n\bigl(H^m(\Gamma)\bigr) \), there exists an index \( i \) such that
\[
\sum_{j=1}^n |a_j^i - a_j|^2 (1+\lambda_j)^s \leq C^2 \|f^i - f\|_{H^s(\Gamma)}^2 \leq C^2 \epsilon^2.
\]
We now introduce the Euclidean sets
\begin{equation*}
    E = \Big\{ \boldsymbol{x} \in \mathbb{R}^n \big| \sum_{j=1}^n |x_j|^2 C^2(1+\lambda_j)^m \leq 1  \Big\},
\end{equation*}
and
\begin{equation*}
    E_i = \Big\{ \boldsymbol{x} \in \mathbb{R}^n \big| \sum_{j=1}^n \frac{|x_j-a_j^i|^2 (1+\lambda_j)^s}{C^2\epsilon^2} \leq 1  \Big\}.
\end{equation*}
It follows that $E \subset \cup_{i=1}^{2^n} E_i$. By comparing the volumes of these sets, we obtain
\[
(2C\epsilon)^n \prod_{j=1}^n \frac{1}{(1+\lambda_j)^{\frac{s}{2}}} \geq \frac{1}{C^n} \prod_{j=1}^n \frac{1}{(1+\lambda_j)^{\frac{m}{2}}},
\]
Rearranging this inequality yields
\begin{equation*}
    \epsilon \geq \frac{1}{2 C^2} \bigg( \prod_{j=1}^n (1+\lambda_j)^{\frac{s-m}{2}} \bigg)^{\frac{1}{n}} \geq \frac{1}{2 C^2} (1+\lambda_n)^{\frac{s-m}{2}} \gtrsim n^{-\frac{m-s}{d}}.
\end{equation*}

\end{proof}

Under the approximation hypothesis of Theorem~\ref{thm: metric entropy and convergence rate}, its upper bound and the lower bound of Theorem~\ref{thm: metric entropy} give
\begin{equation*}
    n^{-\frac{m-s}{d}} \lesssim \epsilon_n\Bigl(B_1\bigl(H^m(\Gamma)\bigr)\Bigr)_{H^s(\Gamma)} \lesssim \left(\frac{n}{\log_2 n}\right)^{-\alpha}.
\end{equation*}
This implies \(\alpha\leq(m-s)/d\).

\subsection{Equivalence of Sobolev space definitions}
\label{subsec: equivalence of the definitions of Sobolev spaces}

We provide the proof of Theorem~\ref{thm: equivalence of the definitions of Sobolev spaces}.

\begin{proof}
We give the details for \(0<s\leq 1\) and \(1\leq p<\infty\). First let \(f\in C^r(\Gamma)\). The partition of unity gives
\begin{equation*}
    \|f\|_{W^{s,p}(\Gamma)} \leq \sum_{i=1}^{m} \|\xi_i f\|_{W^{s,p}(\Gamma)}.
\end{equation*}
We take the coordinate domains \(O'_i\) to be balls with closures contained in larger graph domains, so \(\nabla a_i\) is bounded on \(O'_i\). The surface change of variables gives
\begin{equation*}
    \|\xi_i f\|^p_{L^p(\Gamma)}
    = \int_{O'_i} |f_i(\boldsymbol{x}')|^p
       \sqrt{1+|\nabla a_i(\boldsymbol{x}')|^2}\,\operatorname{d}\boldsymbol{x}'
    \simeq \|f_i\|^p_{L^p(O'_i)}.
\end{equation*}

\emph{Case 1. \(s=1\).}
In graph coordinates, the inverse metric \((g^{ac})\) is uniformly positive definite and bounded. Thus
\begin{equation*}
    \big|(\nabla_\Gamma(\xi_i f))\circ \varphi_i^{-1}
       (\boldsymbol{x}',a_i(\boldsymbol{x}'))\big|^2
    = \sum_{a,c=1}^d g^{ac}\frac{\partial f_i}{\partial x'_a}
                             \frac{\partial f_i}{\partial x'_c}
    \simeq |\nabla f_i(\boldsymbol{x}')|^2.
\end{equation*}
Taking the \(p/2\) power and integrating with the surface area factor gives
\begin{equation*}
    \|\nabla_\Gamma(\xi_i f)\|^p_{L^p(\Gamma)}
    \simeq \|\nabla f_i\|^p_{L^p(O'_i)}.
\end{equation*}
Together with the \(L^p\) estimate and the partition of unity, this gives
\begin{equation*}
    \|f\|_{W^{1,p}(\Gamma)} \lesssim \|f\|^*_{W^{1,p}(\Gamma)}.
\end{equation*}
For the reverse inequality, the product rule gives
\(\|\xi_i f\|_{W^{1,p}(\Gamma)}\lesssim \|f\|_{W^{1,p}(\Gamma)}\).
The local norm equivalences and the finite sum over the charts then yield
\(\|f\|^*_{W^{1,p}(\Gamma)}\lesssim \|f\|_{W^{1,p}(\Gamma)}\).

\emph{Case 2. \(0<s<1\).}
Since \(\xi_i f\) vanishes outside \(\Gamma\cap U_i\), its Gagliardo seminorm satisfies
\begin{equation*}
    \begin{aligned}
        [\xi_i f]^p_{W^{s,p}(\Gamma)}
        &= \int_{\Gamma\cap U_i}\int_{\Gamma\cap U_i}
           \frac{|(\xi_i f)(\boldsymbol{x})-(\xi_i f)(\boldsymbol{y})|^p}
                {|\boldsymbol{x}-\boldsymbol{y}|^{sp+d}}\,
           \operatorname{d}A_{\boldsymbol{y}}\operatorname{d}A_{\boldsymbol{x}}\\
        &\quad + 2\int_{\Gamma\setminus U_i}\int_{\Gamma\cap U_i}
           \frac{|(\xi_i f)(\boldsymbol{y})|^p}{|\boldsymbol{x}-\boldsymbol{y}|^{sp+d}}\,
           \operatorname{d}A_{\boldsymbol{y}}\operatorname{d}A_{\boldsymbol{x}}.
    \end{aligned}
\end{equation*}
In the first term, the graph parametrization gives
\(|\boldsymbol{x}-\boldsymbol{y}|\simeq|\boldsymbol{x}'-\boldsymbol{y}'|\) by the boundedness of \(\nabla a_i\). The area factors for both variables are bounded above and below, so this term is comparable to \([f_i]^p_{W^{s,p}(O'_i)}\). In the second term, \(\operatorname{supp}\xi_i\) has positive distance from \(\Gamma\setminus U_i\), so the term is bounded by \(C\|f_i\|^p_{L^p(O'_i)}\). Consequently,
\begin{equation*}
    \|\xi_i f\|_{W^{s,p}(\Gamma)} \simeq \|f_i\|_{W^{s,p}(O'_i)}.
\end{equation*}
Summing over the charts gives \(\|f\|_{W^{s,p}(\Gamma)}\lesssim\|f\|^*_{W^{s,p}(\Gamma)}\).
For the reverse inequality, write
\begin{equation*}
    (\xi_i f)(\boldsymbol{x})-(\xi_i f)(\boldsymbol{y})
    =\xi_i(\boldsymbol{x})\bigl(f(\boldsymbol{x})-f(\boldsymbol{y})\bigr)
      +f(\boldsymbol{y})\bigl(\xi_i(\boldsymbol{x})-\xi_i(\boldsymbol{y})\bigr).
\end{equation*}
The first term is controlled by \([f]_{W^{s,p}(\Gamma)}\). The Lipschitz bound for \(\xi_i\) makes the kernel in the second term integrable since \(p-sp>0\), so that term is controlled by \(\|f\|_{L^p(\Gamma)}\). Thus \(\|\xi_i f\|_{W^{s,p}(\Gamma)}\lesssim\|f\|_{W^{s,p}(\Gamma)}\), and the local norm equivalence yields \(\|f\|^*_{W^{s,p}(\Gamma)}\lesssim\|f\|_{W^{s,p}(\Gamma)}\).

For \(f\in W^{s,p}(\Gamma)\), the same local estimates apply, using the weak chain rule when \(s=1\). Each \(f_i\) can be approximated in \(W^{s,p}(O'_i)\) by mollifications supported in a fixed compact subset of \(O'_i\). Pulling these approximants back to \(\Gamma\), extending by zero, and summing gives \(C^r(\Gamma)\) approximants to \(f\) in \(W^{s,p}(\Gamma)\). The norm equivalence therefore identifies the two spaces.

For higher orders, repeated use of the chain and product rules expresses iterated tangential derivatives in terms of coordinate derivatives and conversely. The chart coefficients are bounded for the integer-order estimates and Lipschitz for the fractional seminorm estimates. Applying the local comparisons and the same approximation argument to the higher-order norms gives the result for \(1<s\leq r\).
\end{proof}

\subsection{Two prototypical differential operators}
This subsection verifies that two prototypical differential operators satisfy Assumption \ref{asm:operatorL}.

\subsubsection{Second-order linear elliptic operator}
We define the second-order linear elliptic operator on $\Gamma$ as follows:
\begin{equation}\label{eq: second-order linear elliptic operator}
    \mathcal{L}_\Gamma u = -\sum_{i,j=1}^{d+1} \underline{D}_i(a_{ij} \underline{D}_j u)
- \sum_{i=1}^{d+1} \underline{D}_i(a_i u)
+ \sum_{i=1}^{d+1} b_i \underline{D}_i u + c u,
\end{equation}
where the coefficient functions satisfy the regularity conditions
\[
a_{ij}, a_i \in C^1(\Gamma), b_i, c \in L^\infty(\Gamma) \quad (i,j = 1,\dots,d+1).
\]
We assume that the coefficient vectors \( \big(a_1(\boldsymbol{x}), \dots, a_{d+1}(\boldsymbol{x}) \big)^\intercal \in T_{\boldsymbol{x}}\Gamma \), and that the matrix \( \big(a_{ij}(\boldsymbol{x})\big)_{i,j=1}^{d+1} \) is symmetric and maps \( T_{\boldsymbol{x}}\Gamma \) into itself. The coefficient $c$ is given by $c = \sum_{i=1}^{d+1} \underline{D}_ia_i$.

We assume the Ladyzhenskaya condition holds with a constant \(c_0>0\), so that
\[
\sum_{i,j=1}^{d+1} a_{ij}\xi_i\xi_j + \sum_{i=1}^{d+1} a_i\xi_0\xi_i + \sum_{i=1}^{d+1} b_i\xi_i\xi_0 + c\xi_0^2
\geq c_0 \sum_{i=1}^{d+1} \xi_i^2
\]
almost everywhere on \( \Gamma \) for all \( \boldsymbol{\xi} = (\xi_1, \dots, \xi_{d+1}) \in \mathbb{R}^{d+1} \) with \( \boldsymbol{\xi} \cdot \boldsymbol{\nu} = 0 \) and
all \( \xi_0 \in \mathbb{R} \).

\begin{theorem}\label{thm: second-order linear elliptic operator}
    For \(k\geq 3\), the operator \(\mathcal{L}_\Gamma\) in \eqref{eq: second-order linear elliptic operator} satisfies Assumption~\ref{asm:operatorL} with \(m=s=2\).
\end{theorem}
\begin{proof}
    The operator is linear and the choice of \(c\) gives \(\mathcal{L}_\Gamma 1=0\).
    For \(u\in H^2(\Gamma)\), the vector fields with components \(\sum_j a_{ij}\underline{D}_j u\) and \(a_i u\) are tangential. Integrating the two divergence terms by parts and using the Ladyzhenskaya condition with \(\xi_0=u\) and \(\boldsymbol{\xi}=\nabla_\Gamma u\) gives
    \begin{equation*}
        \int_\Gamma u\,\mathcal{L}_\Gamma u\,\operatorname{d}A
        \geq c_0 \|\nabla_\Gamma u\|_{L^2(\Gamma)}^2.
    \end{equation*}
    If \(\mathcal{L}_\Gamma u=0\), then \(\nabla_\Gamma u=0\), so \(u\) is constant by connectedness. For mean-zero \(u\), the same inequality, Cauchy--Schwarz, and the Poincaré inequality give
    \begin{equation*}
        \|u\|_{H^1(\Gamma)} \lesssim \|\mathcal{L}_\Gamma u\|_{L^2(\Gamma)}.
    \end{equation*}
    In local coordinates, the leading coefficients are \(C^1\) and uniformly elliptic by the Ladyzhenskaya condition with \(\xi_0=0\). The lower-order coefficients are bounded. Applying local \(H^2\) regularity on a finite chart cover gives
    \(\|u\|_{H^2(\Gamma)}\lesssim \|\mathcal{L}_\Gamma u\|_{L^2(\Gamma)}+\|u\|_{H^1(\Gamma)}\).
    Hence, for mean-zero \(u\),
    \begin{equation*}
        \|u\|_{H^2(\Gamma)} \lesssim \|\mathcal{L}_\Gamma u\|_{L^2(\Gamma)}.
    \end{equation*}
    The product rule, the symmetry of \((a_{ij})\), and the choice of \(c\) give the non-divergence form
    \begin{equation*}
        \mathcal{L}_\Gamma u = - \sum_{i,j=1}^{d+1} a_{ij}\underline{D}_i \underline{D}_j u
        + \sum_{i=1}^{d+1} \Big(b_i - a_i - \sum_{j=1}^{d+1} \underline{D}_j a_{ij} \Big) \underline{D}_i u.
    \end{equation*}
    Since these coefficients are bounded, \(\|\mathcal{L}_\Gamma u\|_{L^2(\Gamma)}\lesssim\|u\|_{H^2(\Gamma)}\) for all \(u\in H^2(\Gamma)\). We denote the coefficient matrix and vector by
    $$
    \boldsymbol{A} = \big( a_{ij} \big)_{i,j = 1}^{d+1} \text{\quad and \quad} \boldsymbol{b} = \Big( b_1 - a_1 - \sum_{j=1}^{d+1} \underline{D}_j a_{1j}, \cdots, b_{d+1} - a_{d+1} - \sum_{j=1}^{d+1} \underline{D}_j a_{d+1,j}    \Big)^\intercal.
    $$
    For the basis function \(\phi(\boldsymbol{x})=\operatorname{ReLU}^k(\boldsymbol{\theta}^*\cdot\tilde{\boldsymbol{x}})\) in Definition~\ref{def: neural network basis}, we use the same formula in the ambient space. Since \(k\geq3\), this function is \(C^2\). Differentiating \eqref{eq: Extrinsic Gradient Operator} once gives the pointwise bound
    \begin{equation*}
        \begin{aligned}
            |\mathcal{L}_\Gamma\phi|
            &\leq \|\boldsymbol{A}\|_2\|(\underline{D}_i\underline{D}_j\phi)_{i,j}\|_2
                 + \|\boldsymbol{b}\|_2\|\nabla_\Gamma\phi\|_2 \\
            &\leq \|\boldsymbol{A}\|_2
                \bigl(\|\nabla^2\phi\|_2+2\|\boldsymbol{\mathcal{H}}\|_2\|\nabla\phi\|_2\bigr)
                +\|\boldsymbol{b}\|_2\|\nabla\phi\|_2.
        \end{aligned}
    \end{equation*}
    Here the matrix norms are Euclidean norms of the entries. Let \(R=\max_{\boldsymbol{x}\in\Gamma}\sqrt{1+\|\boldsymbol{x}\|_2^2}\). Since \(|\boldsymbol{\theta}^*\cdot\tilde{\boldsymbol{x}}|\leq R\) and \(\|\boldsymbol{w}^*\|_2\leq1\), differentiating \(\phi\) gives
    \begin{equation*}
        \max\big\{\|\nabla \phi\|_2, \|\nabla^2 \phi\|_2\big\} \leq k^2R^k.
    \end{equation*}
    Substituting this estimate into the previous inequality yields
    \begin{equation*}
        \|\mathcal{L}_\Gamma\phi\|_{L^\infty(\Gamma)}
        \leq
        \bigl(\|\boldsymbol{A}\|_{L^\infty(\Gamma)}
              (1+2\|\boldsymbol{\mathcal{H}}\|_{L^\infty(\Gamma)})
              +\|\boldsymbol{b}\|_{L^\infty(\Gamma)}\bigr)k^2R^k,
    \end{equation*}
    uniformly in \(\boldsymbol{\theta}^*\).
\end{proof}

\subsubsection{Biharmonic operator}
\label{app:biharmonic-operator}
The mean-zero biharmonic problem has the form
\begin{equation*}
    \Delta_{\Gamma}^{2} u = f \quad \text{on } \Gamma, \quad \int_{\Gamma} u~\operatorname{d}A = 0,
\end{equation*}
where the source term \(f\) satisfies \(\int_\Gamma f~\operatorname{d}A=0\). Set \(\mathcal{L}_\Gamma u=\Delta_\Gamma^2 u\).

\begin{theorem}\label{thm: second-order Beltrami-Laplace operator}
    Under \(r\geq4\) and \(k\geq5\), the biharmonic operator satisfies Assumption~\ref{asm:operatorL} with \(m=s=4\).
\end{theorem}
\begin{proof}
    The operator is linear. For \(u\in H^4(\Gamma)\), write \(u=\sum_{j=1}^{\infty}a_j u_j\) in the eigenbasis of \(-\Delta_\Gamma\) from~\ref{app: metric entropy}. Parseval's identity and the spectral norm equivalence give
    \[
        \|\mathcal{L}_\Gamma u\|_{L^2(\Gamma)}^2
        =\sum_{j=1}^{\infty}\lambda_j^4|a_j|^2
        \lesssim\|u\|_{H^4(\Gamma)}^2.
    \]
    Connectedness gives \(0=\lambda_1<\lambda_2\), with \(u_1\) constant. Hence \(\ker\mathcal{L}_\Gamma=\operatorname{span}\{u_1\}\), and \(a_1=0\) whenever \(u\) has zero mean. Using \(\lambda_j^4\simeq(1+\lambda_j)^4\) for \(j\geq2\), we obtain
    \[
        \|u\|_{H^4(\Gamma)}^2
        \simeq\sum_{j=2}^{\infty}\lambda_j^4|a_j|^2
        =\|\mathcal{L}_\Gamma u\|_{L^2(\Gamma)}^2.
    \]

    For the uniform bound on the basis functions, let \(\boldsymbol{P}=I-\boldsymbol{\nu}\boldsymbol{\nu}^{\intercal}\) be the tangential projection. The extrinsic gradient and divergence formulas give
    \[
        \underline{D}_i v=\sum_{a=1}^{d+1}P_{ia}\partial_a\overline v,
        \qquad
        \Delta_\Gamma v=\sum_{i=1}^{d+1}\underline{D}_i\underline{D}_i v,
    \]
    where \(\overline v\) is an ambient extension of \(v\). For \(\overline v\in C^4\), applying the product rule to the four tangential derivatives in \(\Delta_\Gamma^2 v\) yields
    \[
        |\Delta_\Gamma^2 v|
        \lesssim \sum_{\ell=1}^4\|\nabla^\ell\overline v\|_2
        \quad\text{on }\Gamma.
    \]
    The coefficients involve tangential derivatives of \(\boldsymbol{P}\) through order three and are bounded because \(\Gamma\) is compact and \(r\geq4\). Here \(\|\cdot\|_2\) is the Euclidean norm of the entries of the derivative tensor.

    Use the ambient formula for the basis function \(\phi(\boldsymbol{x})=\operatorname{ReLU}^k(\boldsymbol{\theta}^*\cdot\tilde{\boldsymbol{x}})\), which is \(C^4\) for \(k\geq5\). With \(R=\max_{\boldsymbol{x}\in\Gamma}\sqrt{1+\|\boldsymbol{x}\|_2^2}\), the bounds \(|\boldsymbol{\theta}^*\cdot\tilde{\boldsymbol{x}}|\leq R\) and \(\|\boldsymbol{w}^*\|_2\leq1\) give
    \[
        \|\nabla^\ell\phi\|_2\leq k^\ell R^{k-\ell}\leq k^4R^k
        \quad\text{on }\Gamma,\qquad 1\leq\ell\leq4.
    \]
    Consequently, \(\|\mathcal{L}_\Gamma\phi\|_{L^\infty(\Gamma)}\lesssim k^4R^k\) uniformly in \(\boldsymbol{\theta}^*\).
\end{proof}

\subsection{Estimation of Rademacher complexity}

\begin{theorem}\label{thm: Rademacher}
Fix \(f\in L^\infty(\Gamma)\) and the basis parameters. Under Assumption~\ref{asm:operatorL}, the class
\[
    \mathcal{F}=\big\{(\mathcal{L}_\Gamma u_n-f)^2\mid u_n\in L_{n,M}^k\big\}
\]
satisfies
\[
    \mathcal{R}_N(\mathcal{F})
    \lesssim (M+\|f\|_{L^\infty(\Gamma)})^2 N^{-1/2}.
\]
The constant is independent of \(N\), \(n\), \(M\), \(f\), and the basis parameters.
\end{theorem}

\begin{proof}
Consider the class of residuals
\[
    \mathcal{F}_1=\Big\{-f+\sum_{j=1}^n a_j\mathcal{L}_\Gamma\phi_j
                    \,\Big|\, \|\boldsymbol a\|_2\leq M/\sqrt n\Big\}.
\]
For a fixed collocation sample, Cauchy--Schwarz in the coefficients and in the expectation over the signs gives
\[
\begin{aligned}
    \hat{\mathcal{R}}_N(\mathcal{F}_1)
    &\leq \frac{M}{N\sqrt n}
       \left(\sum_{i=1}^N\sum_{j=1}^n|\mathcal{L}_\Gamma\phi_j(\boldsymbol{x}_i)|^2\right)^{1/2}
       +\frac{1}{N}\left(\sum_{i=1}^N|f(\boldsymbol{x}_i)|^2\right)^{1/2}\\
    &\leq \big(C(k,\Gamma,\mathcal{L}_\Gamma)M+\|f\|_{L^\infty(\Gamma)}\big)N^{-1/2}.
\end{aligned}
\]
The second term in the first line is the contribution from the fixed shift \(-f\). The bound holds for almost every sample by Assumption~\ref{asm:operatorL}.

Taking the expectation over the collocation points gives \(\mathcal{R}_N(\mathcal{F}_1)\leq TN^{-1/2}\), where \(T=\|f\|_{L^\infty(\Gamma)}+C(k,\Gamma,\mathcal{L}_\Gamma)M\). Since \(\|\boldsymbol a\|_1\leq M\), every residual takes values in \([-T,T]\) almost everywhere. The map \(t\mapsto\min\{t^2,T^2\}\) is \(2T\)-Lipschitz, vanishes at zero, and agrees with the square on \([-T,T]\). Applying the contraction inequality \cite[Theorem~12(4)]{Bartlett-2002-RademacherGaussianComplexities} gives
\[
    \mathcal{R}_N(\mathcal{F})
    \lesssim T\,\mathcal{R}_N(\mathcal{F}_1)
    \lesssim T^2N^{-1/2}.
\]
\end{proof}

\section*{References}
\bibliographystyle{elsarticle-num}
\bibliography{references}

\end{document}